\documentclass[10pt]{amsart}
\usepackage{dsfont}
\usepackage{amsmath}
\usepackage{amssymb}
\usepackage{graphicx}
\usepackage{amssymb}
\usepackage{amsfonts}
\usepackage{soul}
\usepackage{mathpazo}
\usepackage{color}
\usepackage{yfonts}
\usepackage{paralist}
\usepackage{stmaryrd}
\usepackage{amsxtra}
\usepackage{latexsym,mathrsfs}
\usepackage{verbatim}
\usepackage{mathabx}

\usepackage{epsfig, enumerate}
\usepackage{color}
\usepackage{hyperref}

\newtheorem{theorem}{Theorem}
\newtheorem*{lemma*}{Claim}
\newtheorem{lemma}[theorem]{Lemma}

\newtheorem{prop}[theorem]{Proposition}

 \theoremstyle{definition}

\numberwithin{theorem}{section}
\numberwithin{equation}{section}
\definecolor{turquoise}{cmyk}{0.65,0,0.1,0.1}
\definecolor{purple}{rgb}{0.65,0,0.65}
\definecolor{green}{rgb}{0, 0.5, 0}
\definecolor{blue}{rgb}{0, 0, 1}
\definecolor{orange}{rgb}{0.8, 0.6, 0.2}
\definecolor{red}{rgb}{0.8, 0.2, 0.2}
\definecolor{brown}{rgb}{0.5, 0.16, 0.16}
\definecolor{rian}{rgb}{0, 0, 1}

\title[odd list edge-covering and coloring]{A note on odd list edge-covering and edge-coloring}

\author{Rian Américo Brito da Silva}

\author{Xu Yang}
\address{Instituto de Computação,  Universidade Federal de Alagoas,
	Av. Lourival Melo Mota, S/N, Maceió, 57072-900, Brasil}
\email{rabs@ic.ufal.br, yang@ic.ufal.br}

\begin{document}
\maketitle
\begin{abstract}
We answer two questions of Petru\v{s}evski and \v{S}krekovski. For every nonnegative integer $k$, we construct a connected bipartite multigraph $G$ with $\mathrm{cov}_{{ol}}(G)=\chi'_{{ol}}(G)=k$. For $k\ge2$, three vertices suffice. This answers Question~3.5. We also prove that both indices are unbounded on three-vertex paths whose two edges are replaced by equally large bouquets, giving a negative answer to Question~3.6.
\end{abstract}

\section{Introduction}
All graphs are finite and loopless. Parallel edges are allowed.
For $F\subseteq E(G)$, the subgraph induced by $F$ has edge set $F$
and vertex set consisting of the endpoints of its edges.
A graph is \emph{odd} if every vertex has odd degree.
An odd edge-covering assigns a nonempty set of colors to each edge
such that, for every color that is used, the edges receiving that
color induce an odd subgraph.
An odd edge-coloring is the special case with exactly one color on each edge.
For an edge-list assignment $L$, every color used on an edge $e$ must
belong to $L(e)$. The numbers $\mathrm{cov}_{{ol}}(G)$ and $\chi'_{{ol}}(G)$ are the least integers $k$ for which every assignment with $|L(e)|\geq k$ admits,
respectively, an odd list covering and an odd list coloring. Thus
\[
\mathrm{cov}_{{ol}}(G)\leq\chi'_{{ol}}(G).
\]
By convention, both indices are zero for an edgeless graph.

A \emph{bouquet} is a set of parallel edges with the same endpoints.
A Shannon triangle has three vertices and a nonempty bouquet on each
of its three vertex pairs. Petru\v{s}evski and \v{S}krekovski~~\cite[Proposition~3.4]{petruvsevski2021odd} showed that
both indices are unbounded on Shannon triangles. In Question~3.6,
they asked whether the indices become bounded when Shannon triangles
are excluded. As stated, the question has a short negative answer.
For any $q\ge1$, take a Shannon triangle with lists of size $q$
that admit no odd covering. Attach a pendant edge and give it a list
of $q$ fresh colors. Any odd list covering of the enlarged graph would restrict to an odd list covering of the original triangle, since none of the colors available on the pendant edge occurs in a list on the triangle. The resulting graph is no longer
a Shannon triangle, although it still contains one.

We show that both indices remain unbounded even when the underlying simple
graph is the three-vertex path \(P_3\). For integers \(m,n\ge 1\), let
\(P_{m,n}\) be obtained from the path \(uvw\) by replacing \(uv\) with a
bouquet of size \(m\) and \(vw\) with a bouquet of size \(n\). Our first
theorem shows that the two bouquets can even have the same size.

\begin{theorem}\label{main3.6}
For every integer $q\geq1$, put $M_q=\binom{2q-1}{q}$. Then
\[
\mathrm{cov}_{{ol}}(P_{M_q,M_q})\geq q+1,
\qquad
\chi'_{\mathrm{ol}}(P_{M_q,M_q})\geq q+1.
\]
Consequently, both indices are unbounded even on triangle-free multigraphs with three vertices.
\end{theorem}

Using the same family of three-vertex multigraphs, we can also answer  Question 3.5, which asks which values the indices can take.

\begin{theorem}\label{main3.5}
For every integer $k\ge0$, there is a connected bipartite loopless multigraph $G$ with $\mathrm{cov}_{{ol}}(G)=\chi'_{{ol}}(G)=k$. For $k\ge 2$, the graph $G$ can be chosen to have three vertices. For $k\ge 3$, one such graph is $P_{2(k-1)^{k-2},\,k-2}$.
\end{theorem}

Theorem~1.2 alone gives a negative answer to Question~3.6, since $k$ can be arbitrarily large. Theorem~1.1 shows that both indices remain unbounded when the two bouquets have equal size.

\section{Solutions to Questions 3.5 and 3.6}

\begin{lemma}\label{disjoint}
In every odd edge-covering of $P_{m,n}$, a color occurs on at most one of the two bouquets.
\end{lemma}
\begin{proof}
Let $u,v,w$ be the vertices of $P_{m,n}$ in path order.
Suppose that, in an odd edge-covering of $P_{m,n}$, a color $c$
occurs on $s>0$ edges of the $uv$-bouquet and on $t>0$ edges
of the $vw$-bouquet.
In the subgraph induced by the edges receiving $c$, the degrees
of $u$ and $w$ are $s$ and $t$, respectively, so both are odd.
But the degree of $v$ in this subgraph is $s+t$, which is even, a contradiction.
\end{proof}

\begin{lemma}\label{bouquet}
Every bouquet admits an odd edge-coloring from any edge-list
assignment in which all lists have size at least two, except that one edge may have a singleton list.
\end{lemma}

\begin{proof}
Let $B$ be a bouquet and $S$ a star with the same number of edges.
Transfer the lists from $B$ to $S$ along a bijection between their
edge sets. The claim in the proof of
\cite[Proposition~3.1]{petruvsevski2021odd}
gives an odd edge-coloring of $S$ from these lists.

If a color is used on $r>0$ edges, then the center of $S$ has degree
$r$ in that color class, so $r$ is odd. Transfer the coloring back
to $B$ along the same bijection. The class of each used color then
has odd degree at both endpoints of $B$. Hence the resulting
coloring is odd and respects the original lists.
\end{proof}

\begin{prop}\label{upper}
For every $m,n\ge1$, $\mathrm{cov}_{{ol}}(P_{m,n})\le\chi_{{ol}}'(P_{m,n})\le\min\{m,n\}+2$.
\end{prop}

\begin{proof}
Assume without loss of generality that $m\ge n$, and let $L$ be an
arbitrary edge-list assignment with $|L(e)|\ge n+2$ for every edge.
Color the $n$ edges of the $vw$-bouquet one at a time, choosing
for each edge a color from its list that has not yet been used.

Remove these $n$ colors from the lists on the bouquet $uv$.
Each reduced list has size at least two, so Lemma~\ref{bouquet} gives an odd
coloring of this bouquet. Both bouquet colorings are odd and use
disjoint sets of colors, so together they give an odd list coloring
of $P_{m,n}$. Since $L$ was arbitrary and every odd coloring is also
an odd cover, we obtain
\[
\operatorname{cov}_{\mathrm{ol}}(P_{m,n})
\le \chi'_{\mathrm{ol}}(P_{m,n})
\le n+2
= \min\{m,n\}+2.
\]
\end{proof}

\begin{proof}[Proof of Theorem~\ref{main3.6}]
The use of all fixed-size subsets of a color set as lists also appears in the proof of~\cite[Proposition 3.4]{petruvsevski2021odd} for Shannon triangles. Here we assign the same family of lists to both bouquets. By Lemma~\ref{disjoint}, in any odd covering, the sets of colors used on the two bouquets are disjoint.

Fix an integer $q\ge 1$ and let $U$ be a set of $2q-1$ colors.
Each bouquet of $P_{M_q,M_q}$ has $M_q=\binom{2q-1}{q}$ edges.
In each bouquet, assign the $q$-element subsets of $U$ as edge lists,
using each subset exactly once.

Suppose, for a contradiction, that this assignment admits an odd
cover, and let $C_1,C_2$ be the sets of colors actually assigned to the edges of the two
bouquets. By Lemma~\ref{disjoint}, these sets are disjoint, so
\[
|C_1|+|C_2|\le |U|=2q-1.
\]
Hence one of them, say $C_1$, has size at most $q-1$.

Choose a $q$-element subset $S\subseteq U\setminus C_1$, which
exists because $|U\setminus C_1|\ge q$. By construction, every $q$-element
subset of $U$ occurs as an edge list in each bouquet. In particular,
there is an edge $e$ in the first bouquet with $L(e)=S$.
However, any color assigned to $e$ must belong to
$S\cap C_1=\varnothing$, a contradiction.
Thus the assignment admits no odd cover. Since every list has
size $q$ and every odd coloring is also an odd cover, we conclude
that
\[
\chi'_{\mathrm{ol}}(P_{M_q,M_q})
\ge \operatorname{cov}_{\mathrm{ol}}(P_{M_q,M_q})
\ge q+1.
\]
\end{proof}

\begin{proof}[Proof of Theorem~\ref{main3.5}]
For $k=0$, take $G=K_1$, and for $k=1$, take $G=K_2$.
For $k=2$, take $G=P_{1,1}$.
Any lists of size at least two on its two edges allow us to choose
distinct colors, giving an odd list coloring. If both edges receive the same singleton list, each edge must use its unique color. The resulting color class has degree two at the middle vertex, so no odd list covering exists. Thus both indices are two.

Now let $k\geq 3$, put $n=k-2$, and set $m=2(n+1)^n$ and $G=P_{m,n}$.
The vertices of $P_{m,n}$ are $u$, $v$, and $w$.
As $m\geq n$, Proposition~\ref{upper} gives
\[
    \operatorname{cov}_{\mathrm{ol}}(G)
    \leq \chi'_{\mathrm{ol}}(G)
    \leq n+2=k.
\]
It remains to construct an edge-list assignment with all lists of
size $n+1$ that admits no odd covering.

Let $e_1,\ldots,e_n$ be the edges of the $vw$-bouquet.
Choose pairwise disjoint color sets $C_1,\ldots,C_n$, each of
size $n+1$, and put $L(e_i)=C_i$.
Index the edges of the $uv$-bouquet as
\[
    f_{\mathbf c}^{1},\ f_{\mathbf c}^{2},
    \qquad
    \mathbf c=(c_1,\ldots,c_n)\in C_1\times\cdots\times C_n.
\]
There are $(n+1)^n$ such tuples, so this accounts for all $m$ edges.
For each tuple $\mathbf c$, choose a new color $a_{\mathbf c}$,
with all these new colors distinct and outside
$C_1\cup\cdots\cup C_n$, and define
\[
    L(f_{\mathbf c}^{1})=L(f_{\mathbf c}^{2})
    =\{c_1,\ldots,c_n,a_{\mathbf c}\}.
\]
Every list has size $n+1$. Moreover, $a_{\mathbf c}$ appears only
in the lists of the two edges indexed by $\mathbf c$.

We use two edges per tuple so that, if all the colors
\(c_1,\ldots,c_n\) of a tuple \(\mathbf{c}\) are used on the
$vw$-bouquet, its private color \(a_{\mathbf{c}}\) is forced on both edges
indexed by that tuple.

Suppose that an odd $L$-edge-covering $\varphi$ exists.
For each $i$, choose a color $c_i\in\varphi(e_i)$, which is possible
because every edge receives a nonempty set of colors.
By Lemma~\ref{disjoint}, none of $c_1,\ldots,c_n$ can occur on the
$uv$-bouquet. Thus, for \(\mathbf{c}=(c_1,\ldots,c_n)\), the only color that can be
used on either of the two edges indexed by \(\mathbf{c}\) is
\(a_{\mathbf{c}}\). Hence $\varphi(f^1_{\mathbf{c}})=\varphi(f^2_{\mathbf{c}})
  =\{a_{\mathbf{c}}\}$.
Since \(a_{\mathbf{c}}\) appears in no other list, its color class
consists of exactly two parallel edges and has degree two at both
\(u\) and \(v\), a contradiction.
\end{proof}

\noindent{\bf Remark.}
    In fact, the same equality holds for every $m\ge 2(n+1)^n$.
Indeed, give each additional edge of the larger bouquet a list
of $n+1$ fresh colors disjoint from all the original lists.
Any odd list covering would restrict to one of the original
graph, a contradiction. The upper bound follows from
Proposition~\ref{upper}.

\bibliographystyle{plain}
\addcontentsline{toc}{chapter}{Bibliography}
\bibliography{odd_list}

@article{petruvsevski2021odd,
  title={Odd decompositions and coverings of graphs},
  author={Petru{\v{s}}evski, Mirko and {\v{S}}krekovski, Riste},
  journal={European Journal of Combinatorics},
  volume={91},
  pages={103225},
  year={2021},
  publisher={Elsevier}
}

\end{document}